\documentclass[reqno,11pt]{amsart}

\usepackage[left=2.6cm,right=2.6cm,top=2.9cm,bottom=2.9cm]{geometry}
\usepackage{amsmath,amssymb,latexsym,cite,mathrsfs}
\numberwithin{equation}{section}
\usepackage{color,enumitem,graphicx}
\usepackage{cancel}
\usepackage[english]{babel}
\usepackage[colorlinks=true,urlcolor=blue,
citecolor=red,linkcolor=blue,linktocpage,pdfpagelabels,
bookmarksnumbered,bookmarksopen]{hyperref}

\newtheorem{theorem}{Theorem}[section]

\newtheorem{lemma}[theorem]{Lemma}

\newtheorem{remark}[theorem]{Remark}
\newcommand{\Ric}{\operatorname{Ric}}

\renewcommand{\div}{\text{div}}

\title[Liouville-type theorems for the subcritical Laplace equation]{Liouville-type theorems for the subcritical Laplace equation on manifolds with boundary}

\author[H. Alcantara]{Henrique Alcantara}
\address[H. Alcantara]{Federal University of Paraíba, Department of Mathematics, 58051-900, João Pessoa-PB, Brazil}
\email{\href{mailto:henriquebezerraa1999@gmail.com}{henriquebezerraa1999@gmail.com}}

\subjclass[2020]{35J61, 35B53, 53C20, 53C21, 58J32}
\keywords{Neumann boundary condition, Liouville theorems, convex boundary, Ricci curvature, $P$-function}

\begin{document}

\begin{abstract}
Extending a classical theorem of Gidas and Spruck, we prove that every
nonnegative solution of $-\Delta u=u^p$ with homogeneous Neumann boundary
condition on a complete noncompact Riemannian manifold with nonnegative
Ricci curvature and convex boundary vanishes identically, in the whole
subcritical range $1<p<\frac{d+2}{d-2}$ ($1<p<\infty$ if $d=2$).
Together with recent rigidity results for the critical exponent, this gives
a complete Liouville-type picture for this Neumann problem in the range
$1<p\le\frac{d+2}{d-2}$, parallel to the one known for manifolds without
boundary. We also allow some negative Ricci curvature, under a Sobolev
inequality, an integral smallness condition on $\mathrm{Ric}_-$ and a volume
growth condition.
\end{abstract}

\maketitle

\section{Introduction}\label{sec:intro}

Gidas and Spruck \cite[Theorem 1.1]{GS} proved that the only nonnegative
solution of $-\Delta u=u^p$ in $\mathbb R^d$, $d\ge 3$, with
$1<p<\frac{d+2}{d-2}$, is $u\equiv 0$; they also obtained the same
conclusion on complete manifolds with nonnegative Ricci curvature
(see \cite[Theorem 1.2]{GS}). A new proof based on a $P$-function was given
by Ciraolo, Farina and Polvara \cite[Theorem 1.4]{C. F. P}, who also allowed some
negative Ricci curvature under a Sobolev inequality \cite[Theorem 1.5]{C. F. P}.
In the half-space with homogeneous Neumann data, the corresponding
Liouville theorem follows from \cite{GS} by even reflection across $\{x_d=0\}$; see also
\cite[Theorem 1.4]{LZh} for general nonlinear Neumann conditions. In this note we treat the
subcritical range in this Riemannian setting, where no symmetry of the
domain is available.

Let \((M,g)\) be a complete, connected, noncompact Riemannian manifold of
dimension \(d\geq 2\), with nonnegative Ricci curvature and smooth nonempty
convex boundary, i.e.\ \(\mathrm{II}\ge0\) with respect to the outward unit
normal \(\eta\). We study nonnegative solutions of the Neumann problem
\begin{equation}\label{eq.1.1}
\left\{
\begin{aligned}
-\Delta u&=u^p &&\text{in }M,\\
\frac{\partial u}{\partial \eta}&=0 &&\text{on }\partial M,
\end{aligned}
\right.
\end{equation}
where \(1<p<p_S\) and \(p_S\) denotes the critical Sobolev exponent,
\begin{equation}\label{Sobolev expoent}
p_S=
\begin{cases}
\frac{d+2}{d-2} & \text{if } d\geq 3,\\
\infty & \text{if } d=2.
\end{cases}
\end{equation}

For $p=p_S$, \eqref{eq.1.1} is the Euler--Lagrange equation of the Yamabe
problem with minimal boundary studied by Escobar \cite{Escobar92}, and
half-space rigidity in this case was obtained in \cite{Batista}.
Subcritical Liouville theorems, on the other hand, are the basic tool in
blow-up arguments giving a priori estimates, as in \cite{GS2}.

\begin{theorem}\label{Teorema 1}
Let $(M,g)$ be a complete, connected, noncompact Riemannian manifold with nonnegative Ricci curvature, of dimension $d\geq 2$, and with smooth nonempty convex boundary. Let $u\in C^3(M){\cap C^1(\overline M)}$ be a nonnegative solution of
\begin{equation}\label{eq}
\left\{
\begin{aligned}
-\Delta u&=u^p &&\text{in }M,\\
\frac{\partial u}{\partial \eta}&=0 &&\text{on }\partial M
\end{aligned}
\right.
\end{equation}
with $1<p< p_S$. Then $u {\equiv} 0$.
\end{theorem}

In the subcritical case, we can also weaken the condition on the Ricci
curvature, provided that the manifold $M$ satisfies a Sobolev inequality of
the form
\begin{equation}\label{D. Sobolev}
\|\nabla\psi\|_{L^2(M)}
\geq S\|\psi\|_{L^{\nu}(M)},
\qquad \forall\,\psi\in C_c^1(\overline M),
\end{equation}
for some $\nu>2$, where $d\geq 3$. Here the test functions $\psi$ are \emph{not} required to vanish on $\partial M$ (Sobolev inequality of Neumann type). This is essential, since in the proof \eqref{D. Sobolev} is applied to a function that does not vanish on $\partial M$.

More precisely, define the function $\Ric_-:M\rightarrow[0,+\infty)$ by
$ \Ric_-(x)=0$ if $\Ric(x)\geq 0$,
and if $\Ric(x)$ has a negative eigenvalue, then $-\Ric_-(x)$ is the lowest eigenvalue of $\Ric(x)$.

In this setting, our new result is the following.

\begin{theorem}\label{Teorema 2}
Let $(M,g)$ be a complete, connected, noncompact Riemannian manifold with
smooth nonempty convex boundary and dimension $d\geq 3$. Let $u\in C^3(M)\cap C^1(\overline M)$ be a nonnegative
solution to (\ref{eq}) with $1<p<p_S$.
Let  $M$ enjoy a Sobolev inequality (\ref{D. Sobolev}) for some $\nu>2$ and assume that
\begin{equation}\label{D. Ric_}
\|\Ric_-\|_{L^{\frac{\nu}{\nu-2}}(M)}
\leq
\frac{1}{48}(p_S-p)(p-1)(d-2)S^2.
\end{equation}
Assume also that, for a fixed point $x_0\in M$, the volume of the geodesic ball $B_R=B_R(x_0)$ satisfies
\begin{equation}\label{C. V}
V_g(B_R)=O\left(R^{2+\frac{8}{p-1}}\right)
\qquad\text{as }R\longrightarrow+\infty.
\end{equation}
Then $u \equiv 0$.
\end{theorem}

\begin{remark}\label{obs. 1}
The exponent appearing in the volume growth condition (\ref{C. V}) is always
larger than $d$, the dimension of the manifold $M$. Indeed, $2+\frac{8}{p-1}>2(d-1)>d $, since $d\geq 3$ and $1<p<p_{S}$. As we will explain in Section
2, it will be useful to introduce the parameter
\begin{equation}
    n=2\frac{p+1}{p-1}.
\end{equation}
Notice that $n> d$ (since $p<p_S$), hence, in terms of $n$, conditions (\ref{D. Ric_}) and
(\ref{C. V}) can be written as
\begin{equation}
    \|\Ric_-\|_{L^{\frac{\nu}{\nu-2}}(M)}\leq\frac{n-d}{3(n-2)^2}S^2
\end{equation}
and
\begin{equation}
V_g(B_R)=O\left(R^{2(n-1)}\right)
\qquad\text{as }R\longrightarrow+\infty,
\end{equation}
respectively.
\end{remark}

\section{Preliminaries and the $P$-function}

Throughout the article, we assume that $M$ is a complete Riemannian manifold with convex boundary, and that the smooth boundary is nonempty. All distances and metric balls are considered with respect to the intrinsic distance (the distance defined by the lengths of curves in $M$). The exterior unit normal vector field along $\partial M$ is denoted by $\eta$, and the second fundamental form of $\partial M$ is defined by
\begin{equation}\label{2.F.F}
\mathrm{II}(X,Y)=\langle \nabla_X\eta,Y\rangle,
\qquad X,Y\in T\partial M.
\end{equation}
Thus, the condition $\mathrm{II}\geq 0$ means that the boundary is convex.

Let $u$ be a positive solution of
\begin{equation}
\left\{
\begin{aligned}
-\Delta u&=u^p &&\text{in }M,\\
\frac{\partial u}{\partial \eta}&=0 &&\text{on }\partial M,
\end{aligned}
\right.
\end{equation}
where $ 1<p<p_S  $.
Inspired by the work of \cite{C. F. P}, we choose
\begin{equation}\label{mudança}
u=v^{-\frac{2}{p-1}},
\end{equation}
we obtain that $v$ satisfies
\begin{equation}\label{eq. impor}
\Delta v=P \hspace{0.5cm}\text{and}\hspace{0.5cm} \frac{\partial v}{\partial\eta}=0,
\end{equation}
where
\begin{equation}\label{P-função}
P=\frac{1}{v}\left(\frac{n}{2}|\nabla v|^2+\frac{2}{n-2}\right)>0,
\end{equation}
with
\begin{equation}\label{n}
\frac{n}{2}=\frac{p+1}{p-1},
\qquad\text{i.e.}\qquad
p=\frac{n+2}{n-2}.
\end{equation}
Note that, for $d\geq 3$, we have $n> d$, and observe that (\ref{eq. impor})
implies that $\nabla v$ is tangent to $\partial M$ along $\partial M$.
The function $P>0$ is called the $P$-function. The following lemma, which is essentially contained in \cite{C. F. P, Batista}, will be used throughout the paper; we include a proof for
the sake of completeness.

\begin{lemma}\label{lem:P}
 Let $(M,g)$ be a Riemannian manifold of dimension $d\geq 2$. Let $n$ and $P$
 be given by (\ref{n}) and (\ref{P-função}), respectively. If $v$ is a positive
 solution to (\ref{eq. impor}) then
\begin{align}\label{eq. div}
\operatorname{div}\left(P^{t-1}v^{2-n}\nabla P\right)
&\geq
\left(t-\frac12\right)P^{t-2}v^{2-n}|\nabla P|^2 \notag\\
&\quad
+nP^{t-1}v^{1-n}
\left\{\Ric(\nabla v,\nabla v)+\frac{n-d}{n^2}P^2\right\}
\end{align}
in $M$, for every $t\in\mathbb{R}$. On the boundary,
\begin{equation}\label{D P.F}
    \frac{\partial P}{\partial\eta}=-\frac{n}{v}\mathrm{II}(\nabla v,\nabla v)\quad\text{and hence}\quad\frac{\partial P}{\partial\eta}\le0\ \text{ if }\mathrm{II}\ge0.\
\end{equation}
\end{lemma}
\begin{proof}
Inequality \eqref{eq. div} is \cite[Lemma 2.3]{C. F. P}. Its proof is pointwise, based on the Bochner formula, and does not use the absence of boundary. For \eqref{D P.F}, recall from \cite[(2.18)]{C. F. P} that
\[
\nabla P=\frac nv\Big(\nabla^2v-\frac{\Delta v}{n}g\Big)(\nabla v,\cdot)^\sharp .
\]
Since $\langle\nabla v,\eta\rangle=0$ on $\partial M$, this gives $\langle\nabla P,\eta\rangle=\frac nv\nabla^2v(\nabla v,\eta)$. The function $\langle\nabla v,\eta\rangle$ vanishes identically on $\partial M$, and $\nabla v$ is tangent to $\partial M$, so
\[
0=\nabla v\big(\langle\nabla v,\eta\rangle\big)=\nabla^2v(\nabla v,\eta)+\langle\nabla v,\nabla_{\nabla v}\eta\rangle=\nabla^2v(\nabla v,\eta)+\mathrm{II}(\nabla v,\nabla v),
\]
which gives \eqref{D P.F}.
\end{proof}

\section{Proof of the Main Results}

As in \cite{Batista}, we use that $(\overline M,d_g,V_g)$, with $d_g$ the
intrinsic distance, is an $RCD(0,d)$ space when $\Ric\ge0$ and
$\mathrm{II}\ge0$ \cite[Theorem 4.4]{HondaSun}.
In particular, the Bishop--Gromov inequality holds \cite[Theorem 2.3]{Sturm},
and since the volume density is at most Euclidean at every point of
$\overline M$,
\begin{equation}\label{B-G}
V_g(B_R(x))\leq \omega_d R^d,\qquad x\in \overline M,\ R>0.
\end{equation}

This is used only in the proof of Theorem \ref{Teorema 1}; in Theorem \ref{Teorema 2} the volume growth is an assumption.

For any $R>0$, we define the standard Lipschitz cutoff
$\varphi=\varphi_R\in C_c^{0,1}(\overline M)$ by
\begin{equation}\label{Cutoff}
\varphi_R(x):=
\begin{cases}
1, & r(x)\leq R,\\[2mm]
2-\dfrac{r(x)}{R}, & R<r(x)<2R,\\[2mm]
0, & r(x)\geq 2R,
\end{cases}
\end{equation}
where $r(x)=d_g(x_0,x)$, which satisfies
$ 0\leq\varphi_R\leq 1$,
$\operatorname{supp}(\varphi_R)\subset \overline{B_{2R}}$ and
$|\nabla\varphi_R|\leq\frac{1}{R}$
almost everywhere on $M$.

\medskip

\noindent\textit{Proof of Theorem \ref{Teorema 1}.}
When $d=2$, the volume growth (\ref{B-G}) implies that
\begin{equation*}
    \int_{R_0}^{+\infty}\frac{R}{V_g(B_R)}dR\geq \frac{1}{C}\int_{R_0}^{\infty}\frac{dR}{R}=+\infty,
\end{equation*}
that is,
\begin{equation*}
    \frac{R}{V_g(B_R)}\notin L^1(+\infty).
\end{equation*}
By \cite[Theorem 0.7 and Remark 0.8]{Impera}, $M$ is parabolic in the
sense of \cite[Definition 0.5]{Impera}. Since $u\geq 0$ and
\begin{equation*}
\left\{
\begin{aligned}
\Delta u &\leq 0 &&\text{in }M,\\
\frac{\partial u}{\partial \eta}&=0 &&\text{on }\partial M,
\end{aligned}
\right.
\end{equation*}
the function $u_1=-u$ satisfies $\Delta u_1\ge0$ in $M$,
$\partial_\eta u_1=0$ on $\partial M$ and $\sup_Mu_1\le0$. By the definition
of parabolicity, $u_1$ is constant, so $u\equiv c\ge0$. The equation then
gives $0=-\Delta u=c^p$, hence $c=0$ and $u\equiv0$ in $M$.

Now we assume $d\geq 3$.
Since $u\ge0$, we have $\Delta u=-u^p\le0$, so $u$ is superharmonic. If $u(y_0)=0$ at an interior point $y_0$, the strong maximum principle gives $u\equiv0$. If $u\not\equiv0$, then $u>0$ in the interior, and $u(y_0)=0$ at some $y_0\in\partial M$ would be a boundary minimum of a nonconstant superharmonic function. Hopf's lemma would then give $\partial_\eta u(y_0)<0$, contradicting the Neumann condition.
Hence, we may assume that $u>0$ on $\overline M$ and we define $v$ as in (\ref{mudança}).

Since $\Ric\geq 0$ and from (\ref{eq. div}), we have
\begin{align}\label{eq. 3.3}
\left(t-\frac12\right)P^{t-2}v^{2-n}|\nabla P|^2
+\frac{n-d}{n}P^{t+1}v^{1-n}
\leq
\operatorname{div}\left(P^{t-1}v^{2-n}\nabla P\right)
\end{align}
in $M$, for every $t\in\mathbb{R}$. Multiplying (\ref{eq. 3.3}) by $\varphi^\theta$ and integrating both sides of the inequality, where $\varphi$ is the cutoff function given by (\ref{Cutoff}) and $\theta$ is a constant to be chosen later, we have
\begin{align}\label{eq. 3.4}
&\left(t-\frac12\right)
\int_M \varphi^\theta P^{t-2}v^{2-n}|\nabla P|^2\,
+\frac{n-d}{n}
\int_M \varphi^\theta P^{t+1}v^{1-n}\,
\leq
\int_M \varphi^\theta
\operatorname{div}\left(P^{t-1}v^{2-n}\nabla P\right)\,.
\end{align}
Now observe that
\begin{align*}
\int_M\varphi^\theta
\operatorname{div}\left(P^{t-1}v^{2-n}\nabla P\right)\,
&=
\int_M\operatorname{div}\left(\varphi^\theta
P^{t-1}v^{2-n}\nabla P\right)\, \notag\\
&\quad-\theta\int_M\varphi^{\theta-1}P^{t-1}v^{2-n}
\langle\nabla P,\nabla\varphi\rangle\,,
\end{align*}
by the divergence theorem,
\begin{align*}
\int_M\operatorname{div}\left(\varphi^\theta
P^{t-1}v^{2-n}\nabla P\right)\,
=
\int_{\partial M}\varphi^\theta P^{t-1}v^{2-n}
\langle\nabla P,\eta\rangle\, = -n\int_{\partial M}\varphi^{\theta}P^{t-1}v^{1-n}\mathrm{II}(\nabla v,\nabla v),
\end{align*}
where, in the second equality, we use (\ref{D P.F}). Consequently,
\begin{align}\label{eq. 3.5}
\int_M\varphi^\theta
\operatorname{div}\left(P^{t-1}v^{2-n}\nabla P\right)\,
&=-n\int_{\partial M}\varphi^\theta P^{t-1}v^{1-n}
\mathrm{II}(\nabla v,\nabla v)\, \notag\\
&\quad-\theta\int_M\varphi^{\theta-1}P^{t-1}v^{2-n}
\langle\nabla P,\nabla\varphi\rangle\,.
\end{align}
Then, substituting (\ref{eq. 3.5}) into (\ref{eq. 3.4}), we obtain
\begin{align*}
n\int_{\partial M}\varphi^\theta P^{t-1}v^{1-n}
\mathrm{II}(\nabla v,\nabla v)\,&+\left(t-\frac12\right)
\int_M\varphi^\theta P^{t-2}v^{2-n}|\nabla P|^2\,
+\frac{n-d}{n}
\int_M\varphi^\theta P^{t+1}v^{1-n}\, \notag\\
&\qquad\leq
-\theta\int_M\varphi^{\theta-1}P^{t-1}v^{2-n}
\langle\nabla P,\nabla\varphi\rangle\,.
\end{align*}
Now we use Cauchy--Schwarz and Young's inequality to estimate the integral on the right-hand side of the inequality,
\begin{align*}
-\theta\int_M\varphi^{\theta-1}P^{t-1}v^{2-n}
\langle\nabla P,\nabla\varphi\rangle\,
&\leq
\theta\int_M\varphi^{\theta-1}P^{t-1}v^{2-n}
|\nabla P||\nabla\varphi|\,\\
&\leq
\varepsilon\int_M\varphi^\theta P^{t-2}v^{2-n}
|\nabla P|^2\,\\
&\quad+C(\varepsilon)\theta^2
\int_M P^t v^{2-n}|\nabla\varphi|^2
\varphi^{\theta-2}\,,
\end{align*}
thus,
\begin{align}\label{eq. 3.6}
n\int_{\partial M}\varphi^\theta P^{t-1}v^{1-n}
\mathrm{II}(\nabla v,\nabla v)\,
&+\left(t-\frac12-\varepsilon\right)
\int_M\varphi^\theta P^{t-2}v^{2-n}|\nabla P|^2\,
+\frac{n-d}{n}
\int_M\varphi^\theta P^{t+1}v^{1-n}\, \notag\\
&\qquad\leq
C(\varepsilon)\theta^2
\int_M P^t v^{2-n}|\nabla\varphi|^2
\varphi^{\theta-2}\,.
\end{align}
Again, we use Young's inequality (with exponents $\frac{t+1}{t}$ and $t+1$, for $t>0$) to estimate the integral on the right-hand side:
\begin{align*}
&C(\varepsilon)\theta^2
\int_M P^t v^{2-n}|\nabla\varphi|^2\varphi^{\theta-2}\,\\
&\quad=
\int_M
\left(P^{t}v^{(1-n)\frac{t}{1+t}}\varphi^{\theta{\frac{t}{1+t}}}\right)
\left(C(\varepsilon)\theta^2
v^{\frac{1-n}{1+t}}v|\nabla\varphi|^2
\varphi^{\frac{\theta}{t+1}-2}\right)\,\\
&\quad\leq
\varepsilon\int_M P^{t+1}v^{1-n}\varphi^\theta\,
+\widetilde C(\varepsilon,\theta,t)
\int_M v^{2-n+t}|\nabla\varphi|^{2(t+1)}
\varphi^{\theta-2(t+1)}\, .
\end{align*}
Substituting into (\ref{eq. 3.6}), we obtain
\begin{align}\label{eq. 3.7}
n\int_{\partial M}\varphi^\theta P^{t-1}v^{1-n}
\mathrm{II}(\nabla v,\nabla v)\,
&+\left(t-\frac12-\varepsilon\right)
\int_M\varphi^\theta P^{t-2}v^{2-n}|\nabla P|^2\, \notag\\
&+\left(\frac{n-d}{n}-\varepsilon\right)
\int_M\varphi^\theta P^{t+1}v^{1-n}\, \notag\\
&\leq
\widetilde C(\varepsilon,\theta,t)
\int_M v^{-(n-2-t)}|\nabla\varphi|^{2(t+1)}
\varphi^{\theta-2(t+1)}\,.
\end{align}

We choose $\theta\geq 2(t+1)$, taking
\[
t=n-2
\qquad\text{and}\qquad
0<\varepsilon<\frac{n-d}{n},
\]
so that
\[
t-\frac12-\varepsilon>0
\qquad\text{and}\qquad
\frac{n-d}{n}-\varepsilon>0.
\]
For every $3\leq d<n$, since $v^{-(n-2-t)}=1$ for $t=n-2$, using the properties of the cutoff function (\ref{Cutoff}) and (\ref{B-G}), we see that (\ref{eq. 3.7}) implies

\[
\widetilde C\int_M v^{-(n-2-t)}|\nabla\varphi|^{2(t+1)}\varphi^{\theta-2(t+1)}
\le\widetilde C\,\frac{V_g(B_{2R})}{R^{2(n-1)}}\le\widetilde C\,\omega_d2^d\,R^{d-2(n-1)},
\]
so that
\begin{align*}
n\int_{\partial M}\varphi^\theta P^{t-1}v^{1-n}
\mathrm{II}(\nabla v,\nabla v)\,
&+\left(t-\frac12-\varepsilon\right)
\int_M\varphi^\theta P^{t-2}v^{2-n}|\nabla P|^2\, \notag\\
&+\left(\frac{n-d}{n}-\varepsilon\right)
\int_M\varphi^\theta P^{t+1}v^{1-n}\,  \notag\\
&\hspace{2cm}\leq
C_*(\varepsilon,\theta,t)R^{-(n-2)-(n-d)}.
\end{align*}
Since $M$ has convex boundary, we have
\[
\mathrm{II}(\nabla v,\nabla v)\geq 0.
\]
In particular, from the inequality above, we have
\[
\int_{B_R}P^{t+1}v^{1-n}\,
\leq
CR^{-(n-2)-(n-d)},
\]
where $C$ does not depend on $R$. Letting $R\to\infty$, we obtain
\[
P^{t+1}v^{1-n}\equiv 0
\qquad\text{in }M.
\]
This is a contradiction, since $v>0$ and $P>0$. Therefore, $u\equiv 0$.
\qed

\medskip

Now we consider the case of Theorem \ref{Teorema 2}, where we assume that $d\geq 3$
and that the manifold enjoys a Sobolev-type inequality (\ref{D. Sobolev}), i.e.,
\begin{equation*}
\|\nabla\psi\|_{L^2(M)}
\geq S\|\psi\|_{L^{\nu}(M)},
\qquad \forall\,\psi\in C_c^1(\overline M),
\end{equation*}
for some $\nu>2$. We recall that in this case we do not restrict to
manifolds with nonnegative Ricci curvature, but we assume that the
negative part of the Ricci tensor satisfies (\ref{D. Ric_}), i.e.,
\[
\|\operatorname{Ric}_{-}\|_{L^{\frac{\nu}{\nu-2}}(M)}
\leq
\frac{n-d}{3(n-2)^2}S^2
\]
(see Remark \ref{obs. 1}). Moreover, we assume the volume growth condition
(\ref{C. V}), which is given by
\begin{equation*}
V_g(B_R)=O\left(R^{2(n-1)}\right)
\end{equation*}
as $R\to+\infty$ (again, see Remark \ref{obs. 1}).

\medskip

\noindent\textit{Proof of Theorem \ref{Teorema 2}.}
As in the previous theorem, the strong maximum principle and Hopf's lemma show that either $u\equiv0$ or $u>0$ on $\overline M$ (this step does not use any curvature assumption).
Thus, by contradiction, suppose that $u>0$ and we define $v$ as in
(\ref{mudança}).

Let $\varphi$ be a cutoff function as in (\ref{Cutoff}) and let $\theta>0$ be chosen later. From (\ref{eq. impor}) and (\ref{eq. div}) we get
\begin{align}\label{eq. 3.8}
\int_M \varphi^\theta
\operatorname{div}\left(P^{t-1}v^{2-n}\nabla P\right)
&\geq
\int_M\left(t-\frac12\right)
P^{t-2}v^{2-n}|\nabla P|^2\varphi^\theta \notag\\
&\quad+
n\int_M P^{t-1}v^{1-n}
\left\{\Ric(\nabla v,\nabla v)+\frac{n-d}{n^2}P^2\right\}
\varphi^\theta
\end{align}
for every $t\in\mathbb{R}$. Using the divergence theorem, we have
\begin{align*}
\int_{\partial M}\varphi^\theta P^{t-1}v^{2-n}
\langle\nabla P,\eta\rangle\,
&=
\int_M\div\left(\varphi^\theta P^{t-1}v^{2-n}\nabla P\right)\,\\
&=
\int_M\varphi^\theta
\div\left(P^{t-1}v^{2-n}\nabla P\right)\,\\
&\quad+
\theta\int_M\varphi^{\theta-1}P^{t-1}v^{2-n}
\langle\nabla P,\nabla\varphi\rangle\,,
\end{align*}
thus,
\begin{align}\label{eq. 3.9}
\int_M\varphi^\theta
\div\left(P^{t-1}v^{2-n}\nabla P\right)\,
&=
-\theta\int_M\varphi^{\theta-1}P^{t-1}v^{2-n}
\langle\nabla P,\nabla\varphi\rangle\, \notag\\
&\quad
-n\int_{\partial M}\varphi^\theta P^{t-1}v^{1-n}
\mathrm{II}(\nabla v,\nabla v)\,,
\end{align}
where we used (\ref{D P.F}).
Substituting (\ref{eq. 3.9}) into (\ref{eq. 3.8}) and using $\Ric(\nabla v,\nabla v)\ge-\Ric_-|\nabla v|^2$, we obtain
\begin{align*}
&\left(t-\frac12\right)\int_{M}P^{t-2}v^{2-n}
|\nabla P|^2\varphi^\theta
+\frac{n-d}{n}\int_M P^{t+1}v^{1-n}\varphi^\theta+
n\int_{\partial M}\varphi^\theta P^{t-1}v^{1-n}
\mathrm{II}(\nabla v,\nabla v)\\
&\hspace{2cm}\leq
-\theta\int_M\varphi^{\theta-1}P^{t-1}v^{2-n}
\langle\nabla P,\nabla\varphi\rangle
+n\int_M \Ric_-\,\varphi^\theta P^{t-1}v^{1-n}|\nabla v|^2.
\end{align*}
Observe that, by the definition of the $P$-function (\ref{P-função}), we have the inequality
\begin{equation}\label{eq. 3.10}
|\nabla v|^2<\frac{2}{n}vP,
\end{equation}
with this, we obtain
\begin{align*}
&n\int_{\partial M}\varphi^\theta P^{t-1}v^{1-n}
\mathrm{II}(\nabla v,\nabla v)
+\left(t-\frac12\right)\int_M P^{t-2}v^{2-n}
|\nabla P|^2\varphi^\theta
+\frac{n-d}{n}\int_M P^{t+1}v^{1-n}\varphi^\theta\\
&\hspace{2cm}\leq
-\theta\int_M\varphi^{\theta-1}P^{t-1}v^{2-n}
\langle\nabla P,\nabla\varphi\rangle
+2\int_M\Ric_-\,\varphi^\theta P^{t}v^{2-n}.
\end{align*}
By Hölder's inequality, with conjugate exponents
$
\left(\frac{\nu}{2},\frac{\nu}{\nu-2}\right),
$
we have
\[
2\int_M\Ric_-\,\varphi^\theta P^{t}v^{2-n}
\leq
2\|\Ric_-\|_{L^{\frac{\nu}{\nu-2}}}
\left\|v^{2-n}\varphi^\theta P^{t}\right\|_{L^{\frac{\nu}{2}}},
\]
consequently,
\begin{align*}
&n\int_{\partial M}\varphi^\theta P^{t-1}v^{1-n}
\mathrm{II}(\nabla v,\nabla v)
+\left(t-\frac12\right)\int_M P^{t-2}v^{2-n}
|\nabla P|^2\varphi^\theta
+\frac{n-d}{n}\int_M P^{t+1}v^{1-n}\varphi^\theta\\
&\hspace{2cm}\leq
2\|\Ric_-\|_{L^{\frac{\nu}{\nu-2}}}
\left\|v^{2-n}\varphi^\theta P^{t}\right\|_{L^{\frac {\nu}{2}}}
-\theta\int_M\varphi^{\theta-1}P^{t-1}v^{2-n}
\langle\nabla P,\nabla\varphi\rangle.
\end{align*}
Hence, by Young's inequality,
\begin{align}\label{eq. 3.11}
&n\int_{\partial M}\varphi^\theta P^{t-1}v^{1-n}
\mathrm{II}(\nabla v,\nabla v)
+\left(t-\frac12-\varepsilon\right)
\int_M P^{t-2}v^{2-n}|\nabla P|^2\varphi^\theta \notag
+\frac{n-d}{n}\int_M P^{t+1}v^{1-n}\varphi^\theta\\
&\hspace{2cm}\leq
2\|\Ric_-\|_{L^{\frac{\nu}{\nu-2}}}
\left\|v^{2-n}\varphi^\theta P^{t}\right\|_{L^{\frac {\nu}{2}}}
+\frac{\theta^2}{4\varepsilon}
\int_M P^t\varphi^{\theta-2}v^{2-n}|\nabla\varphi|^2.
\end{align}
Since
\begin{align*}
    P^{t-2}v^{2-n}|\nabla P|^2\varphi^{\theta}&= \left|v^{1-\frac{n}{2}}\varphi^{\frac{\theta}{2}}P^{\frac{t}{2}-1}\nabla P\right|^2=\frac{4}{t^2}\left|v^{1-\frac{n}{2}}\varphi^{\frac{\theta}{2}}\nabla P^{\frac{t}{2}}\right|^2 \\
    &=\frac{4}{t^2}v^{2-n}\varphi^{\theta}|\nabla P^{\frac{t}{2}}|^2
\end{align*}
and
\begin{align*}
\left|\nabla\left(v^{1-\frac n2}\varphi^{\frac\theta2}
P^{\frac t2}\right)\right|^2
&\leq
3\left(1-\frac n2\right)^2v^{-n}\varphi^\theta P^t|\nabla v|^2+
3\frac{\theta^2}{4}\varphi^{\theta-2}v^{2-n}P^t|\nabla\varphi|^2\\
&\quad+
3v^{2-n}\varphi^\theta|\nabla P^{\frac t2}|^2,
\end{align*}
i.e.
\begin{align*}
\frac{4}{t^2}v^{2-n}\varphi^\theta
\left|\nabla P^{\frac t2}\right|^2
&\geq
\frac{4}{3t^2}
\left|\nabla\left(v^{1-\frac n2}\varphi^{\frac\theta2}
P^{\frac t2}\right)\right|^2
-\frac{4}{t^2}\left(1-\frac n2\right)^2
v^{-n}\varphi^\theta P^t|\nabla v|^2\\
&\quad-\frac{\theta^2}{t^2}
\varphi^{\theta-2}v^{2-n}P^t|\nabla\varphi|^2,
\end{align*}
we find
\begin{align*}
\left(t-\frac12-\varepsilon\right)
P^{t-2}v^{2-n}|\nabla P|^2\varphi^\theta
&\geq
\left(t-\frac12-\varepsilon\right)\frac{4}{3t^2}
\left|\nabla\left(v^{1-\frac n2}\varphi^{\frac\theta2}
P^{\frac t2}\right)\right|^2\\
&\quad-
\left(t-\frac12-\varepsilon\right)\frac{4}{t^2}
\left(1-\frac n2\right)^2v^{-n}\varphi^\theta P^t|\nabla v|^2\\
&\quad-
\left(t-\frac12-\varepsilon\right)\frac{\theta^2}{t^2}
\varphi^{\theta-2}v^{2-n}P^t|\nabla\varphi|^2,
\end{align*}
provided $t-\frac{1}{2}-\varepsilon>0$. From (\ref{eq. 3.11}) we obtain
\begin{align*}
    n\int_{\partial M} &\varphi^{\theta}P^{t-1}v^{1-n}\mathrm{II}(\nabla v,\nabla v)+\left(t-\frac{1}{2}-\varepsilon\right)\frac{4}{3t^2}\int_{M}|\nabla(v^{1-n/2} \varphi^{\theta/2}P^{t/2}  )|^2+\frac{n-d}{n}\int_MP^{t+1}v^{1-n}\varphi^{\theta}  \\
   & \leq 2 \|\Ric_-\|_{\frac{\nu}{\nu-2}}\|v^{2-n}\varphi^{\theta} P^{t}\|_{\nu/2} +\frac{\theta^2}{4\varepsilon}\int_M P^t\varphi^{\theta-2}v^{2-n}|\nabla\varphi|^2  \\
   & +\left(t-\frac{1}{2}-\varepsilon\right)\left(1-\frac{n}{2}\right)^2\frac{4}{t^2}\int_Mv^{-n}\varphi^{\theta}P^t|\nabla v|^2 \\
   &+ \left(t-\frac{1}{2}-\varepsilon\right)\frac{\theta^2}{t^2}\int_MP^t\varphi^{\theta-2}v^{2-n}|\nabla\varphi|^2
\end{align*}
and from (\ref{eq. 3.10}) we find
\begin{align*}
&n\int_{\partial M}\varphi^\theta P^{t-1}v^{1-n}
\mathrm{II}(\nabla v,\nabla v)
+\left(t-\frac12-\varepsilon\right)\frac{4}{3t^2}
\int_M\left|\nabla\left(v^{1-\frac n2}\varphi^{\frac\theta2}
P^{\frac t2}\right)\right|^2 \notag\\
&\quad+
\frac1n\left[n-d-\left(t-\frac12-\varepsilon\right)
\frac{2(n-2)^2}{t^2}\right]
\int_M P^{t+1}v^{1-n}\varphi^\theta \notag\\
&\leq
2\|\Ric_-\|_{L^{\frac{\nu}{\nu-2}}}
\left\|v^{2-n}\varphi^\theta P^{t}\right\|_{L^{\frac \nu2}}+
\left[\frac{1}{4\varepsilon}
+\left(t-\frac12-\varepsilon\right)\frac{1}{t^2}\right]
\theta^2\int_M P^t\varphi^{\theta-2}v^{2-n}|\nabla\varphi|^2.
\end{align*}
Using the fact that the manifold $M$ has convex boundary, together with the Sobolev inequality (\ref{D. Sobolev}) applied to $\psi=v^{1-\frac n2}\varphi^{\frac\theta2}P^{\frac t2}$, which has compact support in $\overline M$ but does not vanish on $\partial M$, and for which $\|\psi\|^2_{L^\nu}=\|v^{2-n}\varphi^\theta P^t\|_{L^{\nu/2}}$, we obtain
\begin{align}\label{eq. 3.12}
    2\left[\left(t-\frac{1}{2}-\varepsilon\right) \frac{2}{3t^2}S^2-\|\Ric_-\|_{\frac{\nu}{\nu-2}} \right] \|v^{2-n}\varphi^{\theta}P^t\|_{\nu/2} \nonumber \\
     +\frac{1}{n}\left[ n-d-\left( t-\frac{1}{2}-\varepsilon \right)(n-2)^2\frac{2}{t^2}  \right]\int_MP^{t+1}v^{1-n}\varphi^{\theta} \nonumber \\
    \leq \left[ \frac{1}{4\varepsilon} +\left(t-\frac{1}{2}-\varepsilon\right)\frac{1}{t^2}   \right]\theta^2\int_MP^t\varphi^{\theta-2}v^{2-n}|\nabla\varphi|^2.
    \end{align}
Now we choose the parameters in (\ref{eq. 3.12}) in such a way that
\begin{equation}\label{eq. 3.13}
\begin{cases}
\left(t-\frac{1}{2}-\varepsilon\right)\frac{2}{3t^2}S^2-
{\|\operatorname{Ric}_{-}\|_{L^{\frac{\nu}{\nu-2}}}} \geq 0,\\[6pt]
n-d-\left(t-\frac{1}{2}-\varepsilon\right)\frac{2}{t^2}(n-2)^2>0.
\end{cases}
\end{equation}
In particular, we initially choose $t$ and $\varepsilon$ such that
\begin{equation}\label{eq. 3.14}
t-\frac12-\varepsilon>0,
\qquad
n-d-\left(t-\frac12-\varepsilon\right)
\frac{2}{t^2}(n-2)^2>0.
\end{equation}
In particular, we define
\begin{equation}\label{eq. 3.15}
t=n-2,
\qquad
\varepsilon=n-2-\frac12-\frac{n-d}{4}.
\end{equation}
We observe that, since $n>d\geq3$, we have $t>1$ and $\varepsilon>\frac12$.
Moreover, this choice of $t$ and $\varepsilon$ implies that
\[
t-\varepsilon-\frac12=\frac{n-d}{4}>0
\]
and
\[
n-d-\left(t-\frac12-\varepsilon\right)
\frac{2}{t^2}(n-2)^2=\frac{n-d}{2}>0,
\]
and (\ref{eq. 3.14}) is satisfied. Moreover, by noticing that
\[
\left(t-\frac12-\varepsilon\right)\frac{2}{3t^2}S^2
={\frac{n-d}{6(n-2)^2}}S^2,
\]
we see that the first inequality in \eqref{eq. 3.13} is satisfied thanks to the hypothesis (\ref{D. Ric_}) on
$
\|\Ric_-\|_{L^{\frac{\nu}{\nu-2}}}.
$

Now, since (\ref{eq. 3.13}) holds, from (\ref{eq. 3.12}) we obtain
\begin{equation}\label{eq. 3.16}
c_1\left\|v^{2-n}\varphi^\theta P^t\right\|_{L^{\frac \nu2}}
+c_2\int_M P^{t+1}v^{1-n}\varphi^\theta
\leq
\theta^2\int_M P^t\varphi^{\theta-2}v^{2-n}|\nabla\varphi|^2,
\end{equation}
where
$
c_1=c_1(n,d,S,\|\Ric_-\|_{L^{\frac{\nu}{\nu-2}}}){\ge}0$
and
$c_2=c_2(n,d)>0.
$
Now estimate the last term in (\ref{eq. 3.16}). We write
\begin{align}\label{eq. 3.17}
\theta^2\int_M P^t\varphi^{\theta-2}v^{2-n}|\nabla\varphi|^2
&=
\int_M
\left(P^{t+1}v^{1-n}\varphi^\theta\right)^{\frac{t}{t+1}}
\left(\theta^2v^{\frac{1-n}{t+1}}v
\varphi^{\frac{\theta}{t+1}-2}|\nabla\varphi|^2\right).
\end{align}
Using Young's inequality with exponents
$
\left(\frac{t+1}{t},t+1\right),
$
we obtain
\begin{align*}
\theta^2\int_M P^t\varphi^{\theta-2}v^{2-n}|\nabla\varphi|^2
&\leq
\frac{c_2}{2}\int_M P^{t+1}v^{1-n}\varphi^\theta\\
&\quad+
C(c_2,\theta)\int_M
v^{2-n+t}\varphi^{\theta-2(t+1)}
|\nabla\varphi|^{2(t+1)}.
\end{align*}
Choosing $\theta>2(t+1)$ and using the properties of $\varphi$, from (\ref{eq. 3.16}) we obtain
\begin{align}\label{eq. 3.18}
c_1\left\|v^{2-n}\varphi^\theta P^t\right\|_{{\frac \nu2}}
+\frac{c_2}{2}\int_M P^{t+1}v^{1-n}\varphi^\theta
&\leq
C(c_2,\theta)R^{-2(t+1)}
\int_{B_{2R}\setminus B_R}v^{2-n+t} \nonumber \\
&\leq C(c_2,\theta)R^{-2(n-1)}V_g(B_{2R}),
\end{align}
where in the last inequality we have used $t=n-2$. Now, it remains to use the volume growth condition (\ref{C. V}).
If
\[
V_g(B_{2R})=o\left(R^{2(n-1)}\right),
\]
then, letting $R\rightarrow+\infty$, we obtain from (\ref{eq. 3.18}) that
\[
0\leq
c_1\left\|v^{2-n}P^t\right\|_{{\frac \nu2}}
+\frac{c_2}{2}\int_M P^{t+1}v^{1-n}
\leq 0,
\]
which implies that $P\equiv0$, a contradiction.

If
\[
V_g(B_{2R})=O\left(R^{2(n-1)}\right),
\]
then (\ref{eq. 3.18}) gives
\[
c_1\left\|v^{2-n}P^t\right\|_{{\frac \nu2}}
+\frac{c_2}{2}\int_M P^{t+1}v^{1-n}<+\infty,
\]
which implies that
\begin{equation} \label{eq. 3.19}
\lim_{R\to+\infty}
\int_{B_{2R}\setminus B_R}P^{t+1}v^{1-n}=0.
\end{equation}
Since $\operatorname{supp}\nabla\varphi\subset B_{2R}\setminus B_R$, from (\ref{eq. 3.16}) we obtain
\[
c_2\int_M P^{t+1}v^{1-n}\varphi^\theta
\leq
\theta^2\int_M P^t v^{2-n}\varphi^{\theta-2}|\nabla\varphi|^2= \theta^2\int_{B_{2R}\setminus B_R}P^t\varphi^{\theta-2}v^{2-n}|\nabla\varphi|^2.
\]
Arguing as in (\ref{eq. 3.17}) and using Hölder's inequality, we obtain
\begin{align}\label{eq. 3.20}
c_2\int_M P^{t+1}v^{1-n}\varphi^\theta
&\leq
\theta^2
\left(\int_{B_{2R}\setminus B_R}P^{t+1}v^{1-n}\varphi^\theta\right)^{\frac{t}{t+1}} \notag\\
&\quad\times
\left(\int_{B_{2R}\setminus B_R}
v^{2-n+t}\varphi^{\theta-2(t+1)}|\nabla\varphi|^{2(t+1)}
\right)^{\frac{1}{t+1}}.
\end{align}
By repeating the argument in (\ref{eq. 3.18}), from (\ref{eq. 3.20}) we obtain
\[
c_2\int_M P^{t+1}v^{1-n}\varphi^{\theta}
\leq
\theta^2\left(\int_{B_{2R}\setminus B_R}P^{t+1}v^{1-n}\varphi^{\theta}\right)^{\frac{t}{t+1}}
\left(CV_g(B_{2R})R^{-2(n-1)}\right)^{\frac{1}{t+1}}.
\]
Since $V_g(B_{{2R}})={O(R^{2(n-1)})}$, the last factor is bounded, and (\ref{eq. 3.19}) shows that the right-hand side tends to zero as $R\to+\infty$. Since $\varphi=1$ on $B_R$, we obtain
\[
\int_M P^{t+1}v^{1-n}=0,
\]
which implies that $P\equiv0$, the desired contradiction.
\qed

\section*{Data availability statement}
This manuscript has no associated data.

\section*{Conflict of interest statement}
The author declares that there is no conflict of interest.

\section*{Acknowledgments}

The author is grateful to his Ph.D. advisor, Allan Freitas, for his
constant support, for pointing out relevant references, and for many
suggestions that improved the exposition of this work.
This study was financed in part by the Coordena\c{c}\~ao de
Aperfei\c{c}oamento de Pessoal de N\'ivel Superior -- Brasil (CAPES) -- Finance Code 001, and by FAPESQ/PB.

\end{document}